\documentclass[12pt,reqno]{amsart} 

\usepackage{mathrsfs,amsfonts,amsthm,amsmath,amssymb,etoolbox}
\usepackage[dvipsnames]{xcolor} 

\usepackage{enumitem}                
\usepackage{lineno}                 

\usepackage[numbers,sort&compress]{natbib}  

\usepackage{graphics}
\usepackage{graphicx}   
\graphicspath{{images/}} 
\usepackage{subfig}     
\usepackage{rotating}

\usepackage[hyperindex, pdfencoding = auto, psdextra, bookmarksdepth = 4]{hyperref}  
\hypersetup{
    bookmarksopen      = true,
    bookmarksopenlevel = 1,
    bookmarksnumbered  = true,
    pdftitle    = {},
    pdfauthor   = {},
    linktoc     = page,
    anchorcolor = green,
    colorlinks  = true,        
    linkcolor   = black,
    citecolor   = blue,
    filecolor   = blue,
    urlcolor    = magenta,
}

\usepackage[capitalise, noabbrev, nameinlink]{cleveref}    

\usepackage{tikz}

\tikzset{
    lattice vertex/.style={
        circle,draw,fill=white,
        inner sep=0pt,minimum size=5pt},
    lattice marked/.style={
        lattice vertex,fill=black!15,
        double,double distance=0.7pt},
    lattice edge/.style={
        draw=black,line width=0.65pt}}

\usepackage{float} 

\tikzset{
    lattice highlight/.style={draw=black,line width=1.15pt}
}

\theoremstyle{plain}

\newtheorem{theorem}{Theorem}[section]
\newtheorem{lemma}[theorem]{Lemma}

\newtheorem{proposition}[theorem]{Proposition}
\newtheorem{corollary}[theorem]{Corollary}

\theoremstyle{definition}   
\newtheorem{definition}[theorem]{Definition}

\newtheorem{example}[theorem]{Example}

\newcommand*{\settheoremreftype}[1]{%
    \AtBeginEnvironment{#1}{\crefalias{theorem}{#1}}}
\forcsvlist{\settheoremreftype}{lemma,proposition,corollary,question,conjecture,problem,definition,remark,example}

\makeatletter
    \def\subsection{\@startsection{subsection}{2}%
    \z@{.5\linespacing\@plus.7\linespacing}{.3\linespacing}%
    {\normalfont\bfseries}}
\makeatother 

\makeatletter                                         
    \newcommand{\LeftEqNo}{\let\veqno\@@leqno}        
\makeatother

\numberwithin{equation}{section}                      

\begin{document}

\

\vspace{-2cm}

\title[Intermediate subfactor lattices]
{Intermediate subfactor lattices for permutation crossed products}

\author{Xiaoyu Hu}
\address{Xiaoyu Hu, School of Mathematical Sciences, Bohai University, Jinzhou 121000, China}
\email{xiaoyuhu.math@gmail.com}
\thanks{Xiaoyu Hu was partly supported by NSFC (No. 12401089) and Bohai University Doctoral Start-up Fund (No. 0522bs009).}

\author{Minghui Ma}
\address{Minghui Ma, School of Mathematical Sciences, Dalian University of Technology, Dalian, 116024, China}
\email{minghuima@dlut.edu.cn}

\author{Rui Shi}
\address{Rui Shi, School of Mathematical Sciences, Dalian University of Technology, Dalian 116024, China}
\email{ruishi.math@gmail.com}


\makeatletter
\@namedef{subjclassname@2020}{\textup{2020} Mathematics Subject Classification}
\makeatother

\begin{abstract}
Let $\mathcal N\subset\mathcal M$ be a proper irreducible finite-index inclusion of type $\mathrm{II}_1$ factors.
The inclusion has the Boolean tensor property \textup{(BT)} if every finite tensor power has only coordinate intermediate factors.
We show that property \textup{(BT)} can be checked on the tensor square and holds whenever the inclusion is maximal and is not of depth two.
Suppose that $\mathcal N\subset\mathcal M$ has property \textup{(BT)} and $G$ is a finite group acting faithfully on a finite nonempty set $\Omega$.
We classify the intermediate subfactors of $\mathcal N^{\otimes\Omega}\subseteq\mathcal M^{\otimes\Omega}\rtimes_\alpha G$, where $\alpha$ is the induced permutation action, by pairs $(\Gamma,H)$ satisfying $\Gamma\subseteq\Omega$, $H\leqslant G$, and $H\Gamma=\Gamma$.
Moreover, this lattice is isomorphic to an interval in the subgroup lattice of a finite group.
\end{abstract}

\maketitle

\section{Introduction}

  A classical problem in group theory asks which finite lattices can be realized as intervals in subgroup lattices of finite groups \cite{Palfy-95}. In subfactor theory, the intermediate subfactors of an irreducible finite-index inclusion of type $\mathrm{II}_1$ factors form a finite lattice \cite[Theorem~2.2]{Watatani-96}. This raises the corresponding question of which finite lattices can be realized as intermediate subfactor lattices.  For a crossed-product inclusion arising from an outer action of a finite group, the Galois correspondence identifies this lattice with the subgroup lattice of the acting group \cite{JS-97,ILP-98}.  In the present paper, we classify the intermediate subfactors of permutation crossed products under property \textup{(BT)}.
  We also characterize when the interval above a coordinate intermediate factor is the composition of a Boolean lattice and the subgroup lattice of the acting group.

Throughout, let $\mathcal N\subseteq\mathcal M$ be an irreducible finite-index inclusion of type $\mathrm{II}_1$ factors.
We use $\subset$ to denote proper inclusion.
Denote by $\mathcal Lat(\mathcal N\subseteq\mathcal M)$ the lattice of intermediate subfactors ordered by inclusion.
For a finite nonempty set $\Omega$, let
\begin{equation*}
	\mathcal P=\mathcal M^{\otimes\Omega}=\bigotimes_{j\in\Omega}\mathcal M,
\end{equation*}
and let $\iota_j$ denote the embedding of $\mathcal M$ into coordinate $j\in\Omega$.
For every $\Gamma\subseteq\Omega$, let $\mathcal Q_\Gamma$ be the tensor product with tensor factor $\mathcal M$ on $\Gamma$ and $\mathcal N$ elsewhere, that is, $\mathcal Q_\Gamma=\bigl(\bigotimes_{j\in\Gamma}\mathcal M\bigr)\otimes\bigl(\bigotimes_{j\in\Omega\setminus\Gamma}\mathcal N\bigr)$.
In particular, $\mathcal Q_\varnothing=\mathcal N^{\otimes\Omega}$ and $\mathcal Q_\Omega=\mathcal P$.

The \emph{Boolean lattice on $\Omega$} is the power set $2^\Omega$ ordered by inclusion, with meet and join given by intersection and union, respectively.
For $n\geqslant0$, we write $B_n$ for the Boolean lattice on an $n$-element set.

\begin{definition}\label{def BT}
The inclusion $\mathcal N\subset\mathcal M$ has \emph{property \textup{(BT)}}, or the \emph{Boolean tensor property}, if for every finite nonempty set $\Omega$, we have $\mathcal Lat(\mathcal Q_\varnothing\subseteq\mathcal P)=\{\mathcal Q_\Lambda\colon\Lambda\subseteq\Omega\} $.
In this case, $\mathcal Lat(\mathcal Q_\varnothing\subseteq\mathcal P)$ is isomorphic to the Boolean lattice on $\Omega$.
\end{definition}

The following theorem gives a sufficient condition for property \textup{(BT)}.
Here $\mathcal M_1$ denotes the basic construction for $\mathcal N\subseteq\mathcal M$.

\begin{theorem}\label{thm maximal-BT}
A proper irreducible finite-index inclusion $\mathcal N\subset\mathcal M$ that is maximal and is not of depth two has property \textup{(BT)}.
In particular, $\mathcal N\subset\mathcal M$ has property \textup{(BT)} whenever $[\mathcal M\colon\mathcal N]>2$ and $\dim(\mathcal N'\cap\mathcal M_1)=2$.
\end{theorem}

Fix a faithful action of a finite group $G$ on $\Omega$.
The corresponding permutation action $\alpha\colon G\to\operatorname{Aut}(\mathcal P)$ is given by
\begin{equation*}
	\alpha_g(\iota_j(x))=\iota_{gj}(x)\qquad (x\in\mathcal M, j\in\Omega, g\in G).
\end{equation*}
Thus, $\alpha_g(\mathcal Q_\Gamma)=\mathcal Q_{g\Gamma}$.
Write $u_g$ for the canonical unitary operators in $\mathcal P\rtimes_\alpha G$.
Then every element has a unique finite Fourier expansion
\begin{equation*}
	z=\sum_{g\in G}x_gu_g,
	\qquad
	x_g=E_{\mathcal P}(zu_g^*)\in\mathcal P.
\end{equation*}
To investigate the intermediate subfactor lattice of $\mathcal Q_\varnothing\subseteq\mathcal P\rtimes_\alpha G$, we introduce the following notation.
For $\Lambda\subseteq\Omega$, let
\begin{equation*}
	\mathfrak L_\Lambda(G,\Omega)
	=\{(\Gamma,H)\colon\Lambda\subseteq\Gamma\subseteq\Omega, H\leqslant G,H\Gamma=\Gamma\}
\end{equation*}
be a lattice ordered by coordinatewise inclusion:
\begin{equation*}
	(\Gamma_1,H_1)\leqslant(\Gamma_2,H_2)
	\quad\Longleftrightarrow\quad
	\Gamma_1\subseteq\Gamma_2\ \text{ and }\ H_1\leqslant H_2.
\end{equation*}
For the full lattice, write $\mathfrak L(G,\Omega)=\mathfrak L_\varnothing(G,\Omega)$.
Thus, $\mathcal Q_\Gamma\rtimes_\alpha H$ is well defined whenever $(\Gamma,H)\in\mathfrak L(G,\Omega)$.
Our main result is the following classification.

\begin{theorem}\label{thm classification}
Let $\mathcal N\subset\mathcal M$ be a proper irreducible finite-index inclusion of type $\mathrm{II}_1$ factors with property \textup{(BT)} and let $G$ be a finite group acting faithfully on a finite nonempty set $\Omega$.
Then the assignment
\begin{equation*}
	(\Gamma,H)\mapsto\mathcal Q_\Gamma\rtimes_\alpha H
\end{equation*}
is an order isomorphism from $\mathfrak L(G,\Omega)$ onto $\mathcal Lat(\mathcal Q_\varnothing\subseteq\mathcal P\rtimes_\alpha G)$.
\end{theorem}

By \Cref{lem group-lattice}, both lattices in \Cref{thm classification} are isomorphic to an interval in the subgroup lattice of a finite group.

Write $\mathcal Lat(G)$ for the subgroup lattice of $G$.
For finite lattices $\mathcal L_1,\mathcal L_2$, their \emph{composition} $\mathcal L_1\dotplus\mathcal L_2$ defined in \cite{HSX-21} identifies the greatest element of $\mathcal L_1$ with the least element of $\mathcal L_2$, with every element of $\mathcal L_1$ below every element of $\mathcal L_2$.
The following theorem characterizes when every intermediate factor between $\mathcal Q_\Lambda$ and $\mathcal P\rtimes_\alpha G$ is comparable with $\mathcal P$.

\begin{theorem}\label{thm composition}
Under the hypotheses of \Cref{thm classification}, for every $\Lambda\subseteq\Omega$, the following conditions are equivalent:
\begin{enumerate}
\item[$(1)$] $\mathcal Lat(\mathcal Q_\Lambda\subseteq\mathcal P\rtimes_\alpha G)\cong B_{|\Omega\setminus\Lambda|}\dotplus\mathcal Lat(G)$;
\item[$(2)$] every intermediate factor in $ \mathcal Lat(\mathcal Q_\Lambda\subseteq\mathcal P\rtimes_\alpha G)$ is comparable with $\mathcal P$;
\item[$(3)$] $H\Lambda=\Omega$ for every nontrivial subgroup $H\leqslant G$;
\item[$(4)$] $H\Lambda=\Omega$ for every nontrivial subgroup $H\leqslant G$ with prime order.
\end{enumerate}
\end{theorem}

   For irreducible finite-index inclusions of type $\mathrm{II}_1$ factors,
the Jones projections of intermediate subfactors are characterized in
\cite[Corollary~3.3]{Bisch1994}. A single intermediate subfactor
determines the tower of algebras studied in \cite{BJ-97}, while angles
describe the relative position of a pair \cite{SW-94}.
Watatani realized all lattices with at most six elements as intermediate
subfactor lattices except the six-element lattices $\mathcal L_{19}$
and $\mathcal L_{20}$ \cite[Proposition~6.2 and Example~6.1]{Watatani-96}.
Aschbacher realized both as subgroup intervals of finite groups
\cite[Proposition~1]{Aschbacher-08}, yielding subfactor realizations
via the crossed-product Galois correspondence
\cite[Theorem~3.13]{ILP-98}. Xu realized the height-two lattice with
$2n$ atoms as the intermediate lattice of a finite-index, finite-depth
subfactor for each $n\geqslant1$ \cite{XuLattices} and classified the
intermediate subfactors of the Goodman--de la Harpe--Jones subfactors
\cite{Xu-GHJ-10}.

For the tensor product of two irreducible finite-index inclusions of
type $\mathrm{II}_1$ factors, Watatani obtained the four-element Boolean
lattice of intermediate subfactors when both indices exceed two and both
first higher relative commutants are two-dimensional
\cite[Proposition~5.1]{Watatani-96}. Xu studied minimal intermediate
subfactors of non-tensor-product form \cite{Xu-13}, and Palcoux used
Xu's results to characterize when all intermediate subfactors have
tensor product form \cite[Theorem~4.8]{Palcoux-18}.
For $C_2$ acting by transposition on two points, \Cref{lem group-lattice}
recovers Watatani's subgroup interval $[S_2^2,S_3^2\rtimes C_2]$
\cite[Example~6.1]{Watatani-96}. For a fixed permutation action,
\Cref{thm composition} shows that under property \textup{(BT)} the
interval above $\mathcal Q_\Lambda$ is isomorphic to the lattice
composition $B_{|\Omega\setminus\Lambda|}\dotplus\mathcal Lat(G)$
of \cite{HSX-21} precisely when $\Lambda$ meets every orbit of each
prime-order subgroup of $G$.

  The paper is organized as follows. In \Cref{sec pre}, we describe the lattice $\mathfrak L(G,\Omega)$ and its realization as a subgroup interval, prove the normalizer and bimodule lemmas, establish criteria for property \textup{(BT)}, and prove \Cref{thm maximal-BT}. In \Cref{sec proof}, we prove \Cref{thm classification,thm composition} and present examples illustrating the composition criterion and the role of property \textup{(BT)}.

\section{Preliminaries}\label{sec pre}

\subsection{Lattice operations and subgroup intervals}

In the following lemma, we describe the lattice structure of $\mathfrak L(G,\Omega)$ explicitly.

\begin{lemma}\label{lem pair-lattice}
The ordered set $\mathfrak L(G,\Omega)$ is a finite lattice with least element $(\varnothing,\{e\})$ and greatest element $(\Omega,G)$.
Moreover, its operations are
\begin{align*}
	(\Gamma_1,H_1)\wedge(\Gamma_2,H_2)
	&=(\Gamma_1\cap\Gamma_2,H_1\cap H_2)\\
	(\Gamma_1,H_1)\vee(\Gamma_2,H_2)
	&=\bigl(H(\Gamma_1\cup\Gamma_2),H\bigr),
	\qquad H=\langle H_1,H_2\rangle.
\end{align*}
Moreover, $\mathfrak L_\Lambda(G,\Omega)=[(\Lambda,\{e\}),(\Omega,G)]_{\mathfrak L(G,\Omega)}$ for $\Lambda\subseteq\Omega$.
\end{lemma}

\begin{proof}
Since $G$ and $\Omega$ are finite, $\mathfrak L(G,\Omega)$ is finite.
The pairs $(\varnothing,\{e\})$ and $(\Omega,G)$ belong to $\mathfrak L(G,\Omega)$ and are its least and greatest elements, respectively.

Let $(\Gamma_1,H_1),(\Gamma_2,H_2)\in\mathfrak L(G,\Omega)$.
Since the set $\Gamma_1\cap\Gamma_2$ is invariant under $H_1\cap H_2$, it follows that $(\Gamma_1\cap\Gamma_2,H_1\cap H_2)$ belongs to $\mathfrak L(G,\Omega)$ and is a common lower bound.
Moreover, every common lower bound $(\Delta,K)$ satisfies $\Delta\subseteq\Gamma_1\cap\Gamma_2 $ and $K\leqslant H_1\cap H_2 $.
This proves the formula for the meet.

Let $H=\langle H_1,H_2\rangle$ and $\Gamma=\Gamma_1\cup\Gamma_2$.
Since the set $H\Gamma=\bigcup_{h\in H}h\Gamma$ is $H$-invariant and contains $\Gamma$, it follows that $(H\Gamma,H)$ belongs to $\mathfrak L(G,\Omega)$ and is a common upper bound.
Moreover, if $(\Delta,K)$ is another common upper bound, then
\begin{equation*}
	H\leqslant K,\qquad\Gamma\subseteq\Delta,\qquad K\Delta=\Delta.
\end{equation*}
Consequently, $H\Gamma\subseteq K\Delta=\Delta$, and hence $(H\Gamma,H)\leqslant(\Delta,K)$.
This proves the formula for the join.

Finally, for every $(\Gamma,H)\in\mathfrak L(G,\Omega)$, we have
\begin{equation*}
	(\Lambda,\{e\})\leqslant(\Gamma,H)\leqslant(\Omega,G)
	\quad\Longleftrightarrow\quad
	\Lambda\subseteq\Gamma.
\end{equation*}
The asserted interval identity follows from the definition of $\mathfrak L_\Lambda(G,\Omega)$.
\end{proof}

We next realize $\mathfrak L(G,\Omega)$ as an interval in the subgroup lattice of a finite group.
Together with \Cref{thm classification}, this gives such a realization for the intermediate subfactor lattice of $\mathcal Q_\varnothing\subseteq\mathcal P\rtimes_\alpha G$.

\begin{lemma}\label{lem group-lattice}
Let $G$ be a finite group acting faithfully on a finite nonempty set $\Omega$.
Then $\mathfrak L(G,\Omega)$ is isomorphic to an interval in the subgroup lattice of a finite group.
More precisely, we have
\begin{equation*}
    \mathfrak L(G,\Omega)
    \cong[A^\Omega,S_3^\Omega\rtimes G],
    \qquad A=\langle(12)\rangle\leqslant S_3,
\end{equation*}
where $G$ acts by coordinate permutations.
\end{lemma}

\begin{proof}
For $\Gamma\subseteq\Omega$, define $B_\Gamma
    =\Bigl(\prod_{j\in\Gamma}S_3\Bigr)
    \times\Bigl(\prod_{j\in\Omega\setminus\Gamma}A\Bigr) $ and $ G_\Gamma=\{g\in G\colon g\Gamma=\Gamma\}$.
Suppose that $A^\Omega\leqslant D\leqslant S_3^\Omega$.
Since $A$ is maximal in $S_3$, every coordinate projection of $D$ is either $A$ or $S_3$.
Let $\Gamma$ consist of the coordinates where this projection is $S_3$.
For $j\in\Gamma$, let $(S_3)_j$ and $A_j$ denote the copies of $S_3$ and $A$ supported on the $j$-th coordinate, respectively, and write $K_j=D\cap(S_3)_j$.
Given $t\in S_3$, choose $d\in D$ with $d_j=t$.
Conjugation by $d$ preserves $K_j$ and acts on its $j$-th coordinate as conjugation by $t$.
Thus, $K_j$ is normal in $(S_3)_j$.
Combining this with $A_j\leqslant K_j$, we obtain $K_j=(S_3)_j$.
The coordinate projections give $D\leqslant B_\Gamma$, while $A^\Omega\leqslant D$ and $(S_3)_j\leqslant D$ for every $j\in\Gamma$ give $B_\Gamma\leqslant D$.
Consequently, $D=B_\Gamma$.

Let $W=S_3^\Omega\rtimes G$. Since $G_\Gamma$ preserves $B_\Gamma$, we have
\begin{equation*}
    N_W(B_\Gamma)
    =\{w\in W\mid wB_\Gamma w^{-1}=B_\Gamma\}
    \supseteq B_\Gamma\rtimes G_\Gamma.
\end{equation*}
Conversely, suppose that $(s,g)\in W$ normalizes $B_\Gamma$.
Comparison of coordinate projections gives $g\Gamma=\Gamma$.
Thus, $s_jAs_j^{-1}=A$ for $j\notin\Gamma$.
Since $N_{S_3}(A)=A$, we have $s\in B_\Gamma$ and hence $(s,g)\in B_\Gamma\rtimes G_\Gamma$.
Therefore, $N_W(B_\Gamma)=B_\Gamma\rtimes G_\Gamma$.

Now suppose that $A^\Omega\leqslant R\leqslant W$.
By the preceding argument, $R\cap S_3^\Omega=B_\Gamma$ for some $\Gamma\subseteq\Omega$.
Since $S_3^\Omega$ is normal in $W$, this intersection is normal in $R$.
Consequently, we have $B_\Gamma\leqslant R\leqslant N_W(B_\Gamma)=B_\Gamma\rtimes G_\Gamma$.
The subgroup correspondence for the quotient by $B_\Gamma$ gives $R=B_\Gamma\rtimes H$ for some $H\leqslant G_\Gamma$.
Thus, the assignment
\begin{equation*}
    \mathfrak L(G,\Omega)\to[A^\Omega,W],
    \qquad
    (\Gamma,H)\mapsto B_\Gamma\rtimes H,
\end{equation*}
is a lattice isomorphism.
\end{proof}

\subsection{Normalizers and bimodules}

Let $\mathcal U(\mathcal P)$ denote the unitary group of $\mathcal P$.
For every von Neumann subalgebra $\mathcal Q$ of $\mathcal P$, its \emph{normalizer} is defined by $\operatorname{Nor}_{\mathcal P}(\mathcal Q)=\{u\in\mathcal U(\mathcal P)\colon u\mathcal Qu^*=\mathcal Q\}$.

\begin{lemma}\label{lem normalizer}
Let $\mathcal N\subset\mathcal M$ be a proper irreducible finite-index inclusion of type $\mathrm{II}_1$ factors with property \textup{(BT)}.
Then $\operatorname{Nor}_{\mathcal P}(\mathcal Q_\Gamma)=\mathcal U(\mathcal Q_\Gamma)$ for every $\Gamma\subseteq\Omega$.
\end{lemma}

\begin{proof}
Let $u\in\operatorname{Nor}_{\mathcal P}(\mathcal Q_\Gamma)$.
For every operator $x\in\mathcal Q_\Gamma$, we have $uxu^*\in\mathcal Q_\Gamma$ and 
\begin{equation*}
	uxu^*E_{\mathcal Q_\Gamma}(u)=E_{\mathcal Q_\Gamma}(ux)=E_{\mathcal Q_\Gamma}(u)x.
\end{equation*}
It follows that $u^*E_{\mathcal Q_\Gamma}(u)\in\mathcal Q_\Gamma'\cap\mathcal P=\mathbb C1$, and hence $E_{\mathcal Q_\Gamma}(u)=0$ whenever $u\notin\mathcal Q_\Gamma$.

Let $\mathcal D=W^*(\mathcal Q_\Gamma\otimes\mathcal Q_\Gamma,u\otimes u)$.
By property \textup{(BT)} applied to $\mathcal P\otimes\mathcal P$, we can write $\mathcal D=\mathcal Q_{\Gamma_1}\otimes\mathcal Q_{\Gamma_2}$ with $\Gamma\subseteq\Gamma_j\subseteq\Omega$ for $j=1,2$.
Since $u\otimes u$ normalizes $\mathcal Q_\Gamma\otimes\mathcal Q_\Gamma$, the set of finite sums of $x_n(u^n\otimes u^n)$ with $x_n\in\mathcal Q_\Gamma\otimes\mathcal Q_\Gamma$ and $n\in\mathbb Z$ is ultraweakly dense in $\mathcal D$.
The preceding observation gives
\begin{equation*}
	(\mathrm{id}\otimes E_{\mathcal Q_\Gamma})\bigl(x_n(u^n\otimes u^n)\bigr)=
	\begin{cases}
		x_n(u^n\otimes u^n), & u^n\in\mathcal Q_\Gamma,\\
		0, &\mbox{otherwise}.
	\end{cases}
\end{equation*}
By normality, it follows that $(\mathrm{id}\otimes E_{\mathcal Q_\Gamma})(\mathcal D)\subseteq\mathcal Q_\Gamma\otimes\mathcal Q_\Gamma$.
Since $\mathrm{id}\otimes E_{\mathcal Q_\Gamma}$ fixes $\mathcal Q_{\Gamma_1}\otimes1$, we have $\mathcal Q_{\Gamma_1}=\mathcal Q_{\Gamma}$.
Thus, $u\otimes u\in\mathcal Q_\Gamma\otimes\mathcal P$, and hence
\begin{equation*}
	u\otimes u=(E_{\mathcal Q_\Gamma}\otimes\mathrm{id})(u\otimes u)
	=E_{\mathcal Q_\Gamma}(u)\otimes u.
\end{equation*}
Therefore, $u=E_{\mathcal Q_\Gamma}(u)\in\mathcal Q_\Gamma$.
This completes the proof.
\end{proof}

The following lemma gives a criterion for a nonzero $\mathcal N$--$\mathcal N$ bimodule to have the form $\mathcal Nv=v\mathcal N$ for some unitary operator $v$.

\begin{lemma}\label{lem V=Nv=vN}
Let $\mathcal N\subseteq\mathcal M$ be an inclusion of type $\mathrm{II}_1$ factors, and let $V\subseteq\mathcal M$ be a nonzero ultraweakly closed $\mathcal N$--$\mathcal N$ bimodule such that $VV^*,V^*V\subseteq\mathcal N$.
Then $V=\mathcal Nv=v\mathcal N $
for some unitary operator $v\in V$.
\end{lemma}

\begin{proof}
Let $x$ be a nonzero operator in $V$ with polar decomposition $x=u|x|$.
Since $x^*x\in V^*V\subseteq\mathcal N$, the operators $x(x^*x+\varepsilon)^{-1/2}$ for $\varepsilon>0$ belong to $V$ and converge ultraweakly to $u$.
It follows that $u\in V$, and hence $u^*u,uu^*\in\mathcal N$.
Choose a projection $p\in\mathcal N$ such that $p\leqslant u^*u$ and $\tau(p)=1/m$ for some integer $m\geqslant 1$.
Let $u_0=up$ and $q=u_0u_0^*$.
Then
\begin{equation*}
	u_0\in V,\qquad p=u_0^*u_0,\qquad q\in\mathcal N,\qquad\tau(p)=\tau(q)=\frac1m.
\end{equation*}
Choose mutually orthogonal projections $\{e_k\}_{k=1}^m$ in $\mathcal N$ with sum $1$ and $\tau(e_k)=1/m$.
There are partial isometries $a_k,b_k\in\mathcal N$ such that
\begin{equation*}
	a_ka_k^*=b_kb_k^*=e_k,\qquad a_k^*a_k=p,\qquad b_k^*b_k=q.
\end{equation*}
Let $v=\sum_{k=1}^mb_ku_0a_k^*$.
Since each $b_ku_0a_k^*\in V$ is a unitary operator in $e_k\mathcal Me_k$, their sum $v$ is a unitary operator in $V$.
For every $y\in V$, we have
\begin{equation*}
	yv^*\in VV^*\subseteq\mathcal N,
	\qquad
	v^*y\in V^*V\subseteq\mathcal N.
\end{equation*}
This gives $V\subseteq\mathcal Nv\cap v\mathcal N$.
Conversely, $\mathcal Nv,v\mathcal N\subseteq V$ since $V$ is an $\mathcal N$--$\mathcal N$ bimodule.
Therefore, $V=\mathcal Nv=v\mathcal N$.
\end{proof}

\subsection{Property \textup{(BT)}}

We first show that property \textup{(BT)} can be checked on the tensor square.
This criterion will be used to prove \Cref{thm maximal-BT}.

\begin{lemma}\label{lem BT}
Let $\mathcal N\subset\mathcal M$ be a proper irreducible finite-index inclusion of type $\mathrm{II}_1$ factors.
The following conditions are equivalent:
\begin{enumerate}
\item[$(1)$] $\mathcal N\subset\mathcal M$ has property \textup{(BT)};
\item[$(2)$] the intermediate factors of
$\mathcal N\otimes\mathcal N\subset\mathcal M\otimes\mathcal M$ are precisely
\begin{equation*}
    \mathcal N\otimes\mathcal N,\qquad \mathcal M\otimes\mathcal N,\qquad
    \mathcal N\otimes\mathcal M,\qquad \mathcal M\otimes\mathcal M.
\end{equation*}
\end{enumerate}
In particular, either condition implies that $\mathcal N\subset\mathcal M$ is maximal.
\end{lemma}

\begin{proof}
It is clear that $(1)\Rightarrow(2)$.
Suppose that $(2)$ holds.
If $\mathcal N\subset\mathcal K\subset\mathcal M$, then $\mathcal K\otimes\mathcal N$ would be an intermediate factor not in the list.
Thus, $\mathcal N\subset\mathcal M$ is maximal.

We use the tensor-product criterion of \cite[Theorem~4.8]{Palcoux-18}, based on \cite[Proposition~3.5(2)]{Xu-13}.
If a tensor product $\mathcal N_1\otimes\mathcal N_2\subset\mathcal M_1\otimes\mathcal M_2$ of irreducible finite-index inclusions $\mathcal N_j\subset\mathcal M_j$, $j=1,2$, has an intermediate factor that is not of tensor product form, then there are subfactors $\mathcal N_j\subseteq\mathcal Q_j\subset\mathcal P_j\subseteq\mathcal M_j$ such that the inclusions $\mathcal Q_1\subset\mathcal P_1$ and $\mathcal Q_2\subset\mathcal P_2$ are of depth two and have the same index, and $\mathcal Q_1\otimes\mathcal Q_2\subset\mathcal P_1\otimes\mathcal P_2$ has an intermediate factor that is not of tensor product form.
These subfactors are obtained by taking the nearest tensor product intermediates below and above a non-product intermediate, as in the proof of \cite[Theorem~4.8]{Palcoux-18}.

For $\Gamma\subseteq[n]=\{1,2,\ldots,n\}$, let $\mathcal Q_\Gamma$ denote the corresponding coordinate factor.
Suppose that
\begin{equation*}
    \mathcal Lat(\mathcal N^{\otimes n}\subset\mathcal M^{\otimes n})
    =\{\mathcal Q_\Gamma\colon\Gamma\subseteq[n]\}
\end{equation*}
first fails at some $n\geqslant 3$.
Group the first $n-1$ coordinates as one block and the last coordinate as the second block.
By minimality of $n$, every product of intermediates of the two blocks is coordinate.
The failure at $n$ therefore supplies a non-product intermediate.
In the tensor-product criterion, maximality forces the subinterval of the last block to be $\mathcal N\subset\mathcal M$.
In the first block, it has the form $\mathcal Q_{\Gamma_1}\subset\mathcal Q_{\Gamma_2}$ with $\Gamma_1\subset\Gamma_2\subseteq[n-1]$.
Writing $\lambda=[\mathcal M:\mathcal N]>1$, equality of the two indices gives
\begin{equation*}
    \lambda^{|\Gamma_2\setminus\Gamma_1|}
    =[\mathcal Q_{\Gamma_2}:\mathcal Q_{\Gamma_1}]
    =\lambda.
\end{equation*}
Hence precisely one coordinate changes from $\Gamma_1$ to $\Gamma_2$.
After permuting the first $n-1$ coordinates, the subinterval is of the form $\mathcal F\otimes\mathcal N\subset\mathcal F\otimes\mathcal M$, where $\mathcal F$ is the tensor product of the unchanged factors.
The resulting non-product intermediate lies between $(\mathcal F\otimes\mathcal N)\otimes\mathcal N\subset(\mathcal F\otimes\mathcal M)\otimes\mathcal M$.
By \cite[Theorem~A]{GK-96}, every such intermediate is $\mathcal F\otimes\mathcal D$ with $\mathcal D\in\mathcal{L}at(\mathcal N^{\otimes2}\subset\mathcal M^{\otimes2})$.
By $(2)$, we have $\mathcal D=X\otimes Y$ for $X,Y\in\{\mathcal N,\mathcal M\}$.
Thus, $(\mathcal F\otimes X)\otimes Y$ splits across the two blocks, a contradiction.
\end{proof}

Now we prove our first theorem.

\begin{proof}[Proof of \Cref{thm maximal-BT}]
As in the proof of \Cref{lem BT}, a non-product intermediate in the tensor square would give a nontrivial depth-two subinterval of $\mathcal N\subset\mathcal M$.
Maximality forces this subinterval to be the entire inclusion, contrary to hypothesis.
For the last assertion, an intermediate Jones projection lies between $e_{\mathcal N}$ and $1$ in the two-dimensional algebra $\mathcal N'\cap\mathcal M_1$, which forces maximality; see also \cite[Examples~4.3]{Palcoux-18}.
Depth two would imply $[\mathcal M:\mathcal N]=\dim(\mathcal N'\cap\mathcal M_1)=2$ by \cite[Section~3]{NV-00}, a contradiction.
\end{proof}

We next consider crossed-product inclusions associated with a finite group and a subgroup.
The following proposition gives an exact criterion for property \textup{(BT)} in this setting.

\begin{proposition}\label{prop group-BT}
Suppose that $\alpha$ is an outer action of a finite group $G$ on a type $\mathrm{II}_1$ factor $\mathcal N_0$ and $H<G$ is a proper subgroup.
Then the inclusion
\begin{equation*}
    \mathcal N=\mathcal N_0\rtimes_\alpha H
    \subset\mathcal M=\mathcal N_0\rtimes_\alpha G
\end{equation*}
is irreducible and has index $[G:H]$.
Moreover, it has property \textup{(BT)} if and only if $H$ is maximal and nonnormal.
\end{proposition}

\begin{proof}
For every integer $n\geqslant1$, the coordinatewise action of $G^n$ on $\mathcal N_0^{\otimes n}$ is outer.
Thus, the finite-group Galois correspondence \cite{JS-97} identifies the tensor-power intervals with $[H^n,G^n]$.
Also, $\mathcal N'\cap\mathcal M\subseteq
\mathcal N_0'\cap\mathcal M=\mathbb C1$, and the index is $[G:H]$.

Property \textup{(BT)} forces $H$ to be maximal.
If $H$ were normal, the inverse image of the diagonal subgroup of $(G/H)^2$ would be a proper subgroup above $H^2$ with both coordinate projections equal to $G$, contradicting property \textup{(BT)}.
Conversely, suppose that $H$ is maximal and nonnormal.
Let $n\geqslant1$ and $H^n\leqslant L\leqslant G^n$.
Each coordinate projection of $L$ is $H$ or $G$.
If the $j$-th projection is $G$, conjugating the coordinate copy of $H$ by elements of $L$ shows that $L$ contains its normal closure in the $j$-th copy of $G$.
This normal closure is $G$, by maximality and nonnormality.
Hence $L$ is the product of its coordinate projections, proving property \textup{(BT)}.
\end{proof}

\section{Main results}
\label{sec proof}

\subsection{Classification of intermediate subfactors}

We show that every intermediate factor between $\mathcal Q_\varnothing$ and $\mathcal P\rtimes_\alpha G$ contains the individual Fourier components of its elements.

\begin{lemma}\label{lem grading}
Let $\mathcal N\subset\mathcal M$ be a proper irreducible finite-index inclusion of type $\mathrm{II}_1$ factors and let $G$ be a finite group acting faithfully on a finite nonempty set $\Omega$.
\begin{enumerate}
\item[$(1)$] The inclusion $\mathcal Q_\varnothing\subseteq\mathcal P\rtimes_\alpha G$ is irreducible;
\item[$(2)$] For any distinct $g,h\in G$, $L^2(\mathcal P)u_g$ and $L^2(\mathcal P)u_h$ admit no nonzero bounded $\mathcal Q_\varnothing$--$\mathcal Q_\varnothing$ bimodule map;

\item[$(3)$] Every $\mathcal D\in\mathcal Lat(\mathcal Q_\varnothing\subseteq\mathcal P\rtimes_\alpha G)$ satisfies $\mathcal D=\bigoplus_{g\in G}\mathcal D\cap\mathcal Pu_g$;
\item[$(4)$] For every such $\mathcal D$ and every $g\in G$, the restriction of $e_{\mathcal D}$ to $L^2(\mathcal P)u_g$ is the orthogonal projection onto $\overline{\mathcal D\cap\mathcal P u_g}^{\,\|\cdot\|_2}$;
\item[$(5)$] If $\mathcal Q_\Gamma\subseteq\mathcal D$ and $\mathcal D\cap\mathcal Pu_g\ne\{0\}$, then $\mathcal Q_{g\Gamma}\subseteq\mathcal D$.
\end{enumerate}
\end{lemma}

\begin{proof}
Let $\mathcal M_1=\langle\mathcal M,e_{\mathcal N}\rangle$ be the basic construction \cite{Jones-83}.
On $L^2(\mathcal M)$, we write
\begin{equation*}
	L_x\xi=x\xi,\qquad R_x\xi=\xi x,\qquad J\widehat x=\widehat{x^*}.
\end{equation*}
We also use the same notation for the corresponding operators on $L^2(\mathcal P)$.
It is clear that $\langle\mathcal M,e_{\mathcal N}\rangle=R(\mathcal N)'$.
Thus, the basic construction for $\mathcal Q_\varnothing\subseteq\mathcal P$ is given by
\begin{equation*}
	\mathcal P_1=R(\mathcal Q_\varnothing)'=\mathcal M_1^{\otimes\Omega}.
\end{equation*}
Since $[\mathcal M:\mathcal N]<\infty$, both $\mathcal M_1$ and $\mathcal P_1$ are type $\mathrm{II}_1$ factors.
Their normalized traces extend those of $\mathcal M$ and $\mathcal P$, respectively, and are again denoted by $\tau$.

For every $g\in G\setminus\{e\}$ and $\xi\in L^2(\mathcal P_1)$, we claim that
\begin{equation}\label{equ no-intertwiner}
	\xi x=\alpha_g(x)\xi\quad(x\in\mathcal Q_\varnothing)
	\quad\Longrightarrow\quad \xi=0.
\end{equation}
Faithfulness gives $i\in\Omega$ such that $j=gi\ne i$.
Choose a Haar unitary $u\in\mathcal N$ and write $u_i=\iota_i(u)$ and $u_j=\iota_j(u)$.
We define a unitary operator on $L^2(\mathcal P_1)$ by $U_n\eta=u_j^n\eta u_i^{-n}$ for every $n\geqslant 1$.
Then $U_n\to 0$ in the weak-operator topology.
Since $\xi u_i^n=\alpha_g(u_i^n)\xi=u_j^n\xi$, we have $U_n\xi=\xi$.
It follows that $\|\xi\|_2^2=\langle U_n\xi,\xi\rangle\to 0$, which proves \eqref{equ no-intertwiner}.

Suppose that $\sum_{g\in G}x_gu_g\in\mathcal P\rtimes_\alpha G$ commutes with $\mathcal Q_\varnothing$.
Comparing Fourier coefficients and taking adjoints gives $ x_g^*x=\alpha_g(x)x_g^*$ for $x\in\mathcal Q_\varnothing $.
Since $x_g^*\in\mathcal P\subseteq\mathcal P_1$, \eqref{equ no-intertwiner} gives $x_g=0$ for $g\ne e$.
Moreover, we have $x_e\in\mathcal Q_\varnothing'\cap\mathcal P
	=(\mathcal N'\cap\mathcal M)^{\otimes\Omega}
	=\mathbb C1 $.
This proves $(1)$.

Suppose that $g,h\in G$ are distinct and there is a bounded $\mathcal Q_\varnothing$--$\mathcal Q_\varnothing$ bimodule map
\begin{equation*}
	T\colon L^2(\mathcal P)u_g\to L^2(\mathcal P)u_h.
\end{equation*}
Under the identifications $\xi u_g\mapsto\xi$ and $\eta u_h\mapsto\eta$, it is represented by an operator $T_0$ on $L^2(\mathcal P)$ satisfying
\begin{equation*}
	T_0L_x=L_xT_0,
	\qquad
	T_0R_{\alpha_g(x)}=R_{\alpha_h(x)}T_0
	\qquad
	(x\in\mathcal Q_\varnothing).
\end{equation*}
Since $JL_xJ=R_{x^*}$ and $JR_xJ=L_{x^*}$, the operator $A=JT_0J$ belongs to $R(\mathcal Q_\varnothing)'=\mathcal P_1$ and satisfies $A\alpha_g(x)=\alpha_h(x)A$; equivalently, $Ax=\alpha_{hg^{-1}}(x)A $ for $x\in\mathcal Q_\varnothing $.
It follows from \eqref{equ no-intertwiner} that $A=0$, and hence $T=0$.
This proves $(2)$.

For every $g\in G$, let $F_g$ be the orthogonal projection of $L^2(\mathcal P\rtimes_\alpha G)$ onto $L^2(\mathcal P)u_g$.
Both $F_g$ and $e_{\mathcal D}$ commute with the left and right $\mathcal Q_\varnothing$-actions.
Thus, for $h\ne g$, the operator
\begin{equation*}
	F_he_{\mathcal D}F_g\colon L^2(\mathcal P)u_g\to L^2(\mathcal P)u_h
\end{equation*}
is a bounded bimodule map and vanishes by $(2)$.
Since $\sum_{g\in G}F_g=1$, it follows that $F_ge_{\mathcal D}=e_{\mathcal D}F_g$.
Let $x=\sum_{g\in G}x_gu_g\in\mathcal D$.
For every $g\in G$, we have
\begin{equation*}
	e_{\mathcal D}\widehat{x_gu_g}
	=e_{\mathcal D}F_g\widehat x
	=F_ge_{\mathcal D}\widehat x
	=F_g\widehat x
	=\widehat{x_gu_g}.
\end{equation*}
Consequently, $E_{\mathcal D}(x_gu_g)=x_gu_g$, and hence $x_gu_g\in\mathcal D$.
Thus, we have 
\begin{equation*}
	\mathcal D=\bigoplus_{g\in G}\mathcal D\cap\mathcal P u_g.
\end{equation*}
This proves $(3)$.

Commutation with each $F_g$ implies that the restriction of $e_{\mathcal D}$ to $L^2(\mathcal P)u_g$ is an orthogonal projection with range $L^2(\mathcal D)\cap L^2(\mathcal P)u_g$.
By $(3)$ and finiteness of $G$, we have $L^2(\mathcal D)=\bigoplus_{g\in G}\overline{\mathcal D\cap\mathcal P u_g}^{\,\|\cdot\|_2} $.
Thus the range of the restriction is $\overline{\mathcal D\cap\mathcal P u_g}^{\,\|\cdot\|_2}$, which proves $(4)$.

Finally, suppose that $\mathcal Q_\Gamma\subseteq\mathcal D$ and $V=\mathcal D\cap\mathcal Pu_g\ne\{0\}$.
Let $\mathcal K=\mathcal D\cap\mathcal P$ and let $p_g$ be the projection on $L^2(\mathcal P)$ defined by $p_g\xi=e_{\mathcal D}(\xi u_g)u_g^*$.
Since $e_{\mathcal D}$ commutes with the left and right $\mathcal Q_\Gamma$-actions, $p_g$ commutes with left multiplication by $\mathcal Q_\Gamma$ and right multiplication by $\mathcal Q_{g\Gamma}$.
For each $j\in g\Gamma$, these actions contain left multiplication by $\iota_j(\mathcal N)$ and right multiplication by $\iota_j(\mathcal M)$.
On $L^2(\mathcal M)$, we have
\begin{equation*}
	(\mathcal N\cup R(\mathcal M))'
	=\mathcal N'\cap\mathcal M=\mathbb C1.
\end{equation*}
Since $p_g$ commutes with both actions on coordinate $j$, it commutes with every bounded operator on that coordinate.
In particular, $p_g$ commutes with left multiplication by $\iota_j(\mathcal M)$.
Hence $p_g$ commutes with left multiplication by $\mathcal Q_{g\Gamma}$.
For every $x\in\mathcal Q_{g\Gamma}$ and $y\in V$, write $y=au_g$ with $a\in\mathcal P$.
Since
\begin{equation*}
	e_{\mathcal D}\widehat{xy}
	=(p_g\widehat{xa})u_g
	=(xp_g\widehat a)u_g
	=xe_{\mathcal D}\widehat y
	=\widehat{xy},
\end{equation*}
it follows that $xy\in\mathcal D\cap\mathcal Pu_g=V$, and hence $xV\subseteq V$.
The space $V$ is a nonzero $\mathcal K$--$\mathcal K$ bimodule with $VV^*\subseteq\mathcal K$.
The ultraweakly closed linear span of $VV^*$ is therefore a nonzero two-sided ideal of the factor $\mathcal K$, and hence equals $\mathcal K$.
For every $x\in\mathcal Q_{g\Gamma}$, we have $xVV^*\subseteq VV^*\subseteq\mathcal K$.
By ultraweak continuity of left multiplication, we have $x\mathcal K\subseteq\mathcal K$, which gives $x\in\mathcal K$.
Therefore, $\mathcal Q_{g\Gamma}\subseteq\mathcal K\subseteq\mathcal D$.
This proves $(5)$.
\end{proof}

Now we prove our main theorem.

\begin{proof}[Proof of \Cref{thm classification}]
Let $\mathcal D\in\mathcal{L}at(\mathcal Q_\varnothing\subseteq\mathcal P\rtimes_\alpha G)$.
Property \textup{(BT)} gives $\mathcal D\cap\mathcal P=\mathcal Q_\Gamma$ for some $\Gamma\subseteq\Omega$.
Let $\mathcal D_g=\mathcal D\cap\mathcal Pu_g$ for $g\in G$ and let $H=\{g\in G\colon\mathcal D_g\ne\{0\}\}$.
By \Cref{lem grading} $(3)$, we have $\mathcal D=\bigoplus_{g\in G}\mathcal D_g  $.

Fix $g\in H$.
By \Cref{lem grading} $(5)$, we have $\mathcal Q_{g\Gamma}\subseteq\mathcal D\cap\mathcal P=\mathcal Q_\Gamma$.
Since $\mathcal N\subseteq\mathcal M$ is proper, this implies $g\Gamma\subseteq\Gamma$, and hence $g\Gamma=\Gamma$.
It follows that $\alpha_g(\mathcal Q_\Gamma)=\mathcal Q_\Gamma$.
The space $\mathcal D_g$ is a nonzero ultraweakly closed $\mathcal Q_\Gamma$--$\mathcal Q_\Gamma$ bimodule such that $\mathcal D_g\mathcal D_g^*\subseteq\mathcal Q_\Gamma $ and $\mathcal D_g^*\mathcal D_g\subseteq\mathcal Q_\Gamma $.
Applying \Cref{lem V=Nv=vN} to $\mathcal Q_\Gamma\subseteq\mathcal D$, there exists a unitary operator $v_g=x_gu_g\in\mathcal D_g$ with $x_g\in\mathcal P$ such that $\mathcal D_g=\mathcal Q_\Gamma v_g=v_g\mathcal Q_\Gamma$.
In particular, $v_g\mathcal Q_\Gamma v_g^*=\mathcal Q_\Gamma$ and $x_g\in\mathcal U(\mathcal P)$.
Since $\alpha_g(\mathcal Q_\Gamma)=\mathcal Q_\Gamma$, we obtain $x_g\mathcal Q_\Gamma x_g^*=\mathcal Q_\Gamma$, and hence $x_g\in\mathcal Q_\Gamma$ by \Cref{lem normalizer}.
Consequently, $u_g=x_g^*v_g\in\mathcal D$ and $\mathcal D_g=\mathcal Q_\Gamma u_g$.
Thus, $H=\{g\in G\colon u_g\in\mathcal D\}$ is a subgroup of $G$ and $H\Gamma=\Gamma$.
By \Cref{lem grading} $(3)$, we obtain $\mathcal D=\bigoplus_{g\in H}\mathcal Q_\Gamma u_g=\mathcal Q_\Gamma\rtimes_\alpha H $.

Conversely, every $(\Gamma,H)\in\mathfrak L(G,\Omega)$ gives an intermediate algebra $\mathcal Q_\Gamma\rtimes_\alpha H$, which is a factor by \Cref{lem grading} $(1)$.
The parameters are recovered by
\begin{equation*}
	(\mathcal Q_\Gamma\rtimes_\alpha H)\cap\mathcal P=\mathcal Q_\Gamma,
	\qquad
	H=\{g\in G\colon u_g\in\mathcal Q_\Gamma\rtimes_\alpha H\}.
\end{equation*}
Since $\mathcal Q_{\Gamma_1}\subseteq\mathcal Q_{\Gamma_2}$ if and only if $\Gamma_1\subseteq\Gamma_2$, these identities show that the assignment is injective and reflects the order.
It preserves the order by construction.
This completes the proof.
\end{proof}

For every $\Lambda\subseteq\Omega$, restricting the order isomorphism in \Cref{thm classification} to the interval above $(\Lambda,\{e\})$ identifies $\mathfrak L_\Lambda(G,\Omega)$ with $\mathcal Lat(\mathcal Q_\Lambda\subseteq\mathcal P\rtimes_\alpha G)$.

We next apply \Cref{thm classification} to the inclusion $\mathcal Q_\varnothing\rtimes_\alpha G\subseteq\mathcal P\rtimes_\alpha G$.
In this case, the intermediate subfactor lattice is determined by the $G$-orbits in $\Omega$.

\begin{corollary}\label{cor simultaneous}
Under the hypotheses of \Cref{thm classification}, we have
\begin{equation*}
	\mathcal Lat(\mathcal Q_\varnothing\rtimes_\alpha G\subseteq\mathcal{P}\rtimes_\alpha G)
	=\{\mathcal{Q}_\Gamma\rtimes_\alpha G\colon\Gamma\subseteq \Omega,\ G\Gamma=\Gamma\}.
\end{equation*}
In particular, this lattice is isomorphic to the Boolean lattice on the set of $G$-orbits in $\Omega$.
\end{corollary}

\begin{proof}
Under the order isomorphism in \Cref{thm classification}, $\mathcal Q_\varnothing\rtimes_\alpha G$ corresponds to $(\varnothing,G)$.
The pairs in $\mathfrak L(G,\Omega)$ lying above $(\varnothing,G)$ are exactly the pairs $(\Gamma,G)$ with $G\Gamma=\Gamma$.
Restricting the order isomorphism to this interval proves the asserted equality.
The second assertion follows since a subset of $\Omega$ is $G$-invariant if and only if it is a union of $G$-orbits.
\end{proof}

\subsection{The composition criterion}

In this subsection, we prove \Cref{thm composition} by using the order isomorphism in \Cref{thm classification} and provide a concrete example.

\begin{proof}[Proof of \Cref{thm composition}]
Fix $\Lambda\subseteq\Omega$ and let $n=|\Omega\setminus\Lambda|$.
By \Cref{thm classification}, the intermediate subfactor lattice $\mathcal Lat(\mathcal Q_\Lambda\subseteq\mathcal P\rtimes_\alpha G)$ can be identified with $\mathfrak L_\Lambda(G,\Omega)$.
Under this identification, $\mathcal P$ corresponds to $(\Omega,\{e\})$.
In particular,
\begin{equation}\label{equ 2-interval}
	\mathcal Lat(\mathcal Q_\Lambda\subseteq\mathcal P)\cong B_n,
	\qquad
	\mathcal Lat(\mathcal P\subseteq\mathcal P\rtimes_\alpha G)
	\cong\mathcal Lat(G).
\end{equation}
These intervals intersect only at $\mathcal P$ and their union consists precisely of the intermediate factors comparable with $\mathcal P$.
Every element of the first interval lies below every element of the second.

$(1)\Rightarrow(2)$.
The union of the two intervals in \eqref{equ 2-interval} has $2^n+|\mathcal Lat(G)|-1$ elements.
Under $(1)$, this is also the cardinality of the whole intermediate subfactor lattice.
Since the lattice is finite, every intermediate factor belongs to this union and is therefore comparable with $\mathcal P$.

$(2)\Rightarrow(3)$.
Choose a nontrivial subgroup $H\leqslant G$.
Since $\Lambda\subseteq H\Lambda $ and $ H(H\Lambda)=H\Lambda $,
the pair $(H\Lambda,H)$ belongs to $\mathfrak L_\Lambda(G,\Omega)$.
By $(2)$, the pair $(H\Lambda,H)$ is comparable with $(\Omega,\{e\})$.
Since $H$ is nontrivial, we have $(\Omega,\{e\})\leqslant(H\Lambda,H)$.
Thus, $H\Lambda=\Omega$.

$(3)\Rightarrow(4)$.
This is clear.

$(4)\Rightarrow(3)$.
Since every nontrivial subgroup $H\leqslant G$ contains a subgroup $K$ of prime order, it follows from $(4)$ that $\Omega=K\Lambda\subseteq H\Lambda$.
Therefore, $H\Lambda=\Omega$.

$(3)\Rightarrow(1)$.
Let $(\Gamma,H)\in\mathfrak L_\Lambda(G,\Omega)$.
If $H$ is nontrivial, then $\Omega=H\Lambda\subseteq H\Gamma=\Gamma $,
and hence $\Gamma=\Omega$.
Thus, every $(\Gamma,H)\in\mathfrak L_\Lambda(G,\Omega)$ satisfies either $H=\{e\}$ or $\Gamma=\Omega$.
Consequently, every intermediate factor belongs to one of the two intervals in \eqref{equ 2-interval}, and the whole lattice is their composition.
\end{proof}

In the following example, we fix a permutation action of a finite group
$G$ on a sixfold tensor product $\mathcal P$. Moving just one of the two
$\mathcal N$-coordinates yields two nonisomorphic nine-element lattices
of intermediate subfactors. In each lattice, the factors comparable with
$\mathcal P$ form a sublattice isomorphic to $B_2\dotplus\mathcal Lat(G)$.
The unique additional factor covers an atom of this sublattice in the
first case and its least element in the second.

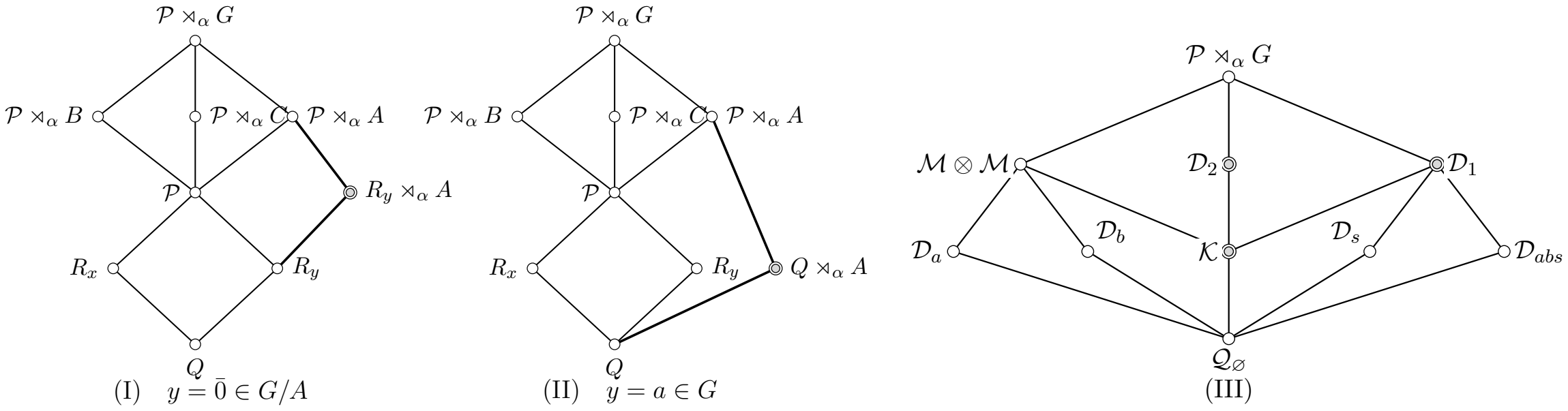
\begin{figure}[!tbp]
\centering
\begin{minipage}[b]{0.56\linewidth}
\centering
\resizebox{\linewidth}{!}{%
\begin{tikzpicture}[x=1cm,y=1cm,every label/.style={font=\small}]
  \foreach \panel/\dx in {1/0,2/6.9}{
    \begin{scope}[xshift=\dx cm]
      \coordinate (q)  at (0,0);
      \coordinate (rx) at (-1.35,1.25);
      \coordinate (ry) at (1.35,1.25);
      \coordinate (p)  at (0,2.50);
      \coordinate (pb) at (-1.60,3.75);
      \coordinate (pc) at (0,3.75);
      \coordinate (pa) at (1.60,3.75);
      \coordinate (t)  at (0,5);

      \ifnum\panel=1
        \coordinate (d) at (2.55,2.50);
        \def\branchbase{ry}
        \def\mixedfactor{R_y\rtimes_\alpha A}
        \def\paneltext{\textup{(I)}\quad y=\bar 0\in G/A}
      \else
        \coordinate (d) at (2.65,1.25);
        \def\branchbase{q}
        \def\mixedfactor{Q\rtimes_\alpha A}
        \def\paneltext{\textup{(II)}\quad y=a\in G}
      \fi

      \foreach \u/\v in {q/rx,q/ry,rx/p,ry/p,
                          p/pb,p/pc,p/pa,pb/t,pc/t,pa/t}
        {\draw[lattice edge] (\u)--(\v);}

      \foreach \u/\v in {\branchbase/d,d/pa}
        {\draw[lattice highlight] (\u)--(\v);}

      \node[lattice vertex,label=below:$Q$]                         at (q)  {};
      \node[lattice vertex,label=left:$R_x$]                        at (rx) {};
      \node[lattice vertex,label=right:$R_y$]                       at (ry) {};
      \node[lattice vertex,label=left:$\mathcal P$]                 at (p)  {};
      \node[lattice vertex,label=left:$\mathcal P\rtimes_\alpha B$]  at (pb) {};
      \node[lattice vertex,label=right:$\mathcal P\rtimes_\alpha C$] at (pc) {};
      \node[lattice vertex,label=right:$\mathcal P\rtimes_\alpha A$] at (pa) {};
      \node[lattice vertex,label=above:$\mathcal P\rtimes_\alpha G$] at (t)  {};
      \node[lattice marked,label=right:$\mixedfactor$]               at (d)  {};

      \node at (0.25,-0.78) {$\paneltext$};
    \end{scope}
  }
\end{tikzpicture}%
}
\end{minipage}\hfill
\begin{minipage}[b]{0.42\linewidth}
\centering
\resizebox{\linewidth}{!}{%
\begin{tikzpicture}[
    x=1cm,y=1cm,
    lattice edge/.style={draw=black,line width=0.65pt},
    lattice vertex/.style={
        circle,draw=black,fill=white,
        inner sep=0pt,minimum size=5pt
    },
    lattice marked/.style={
        lattice vertex,fill=black!15,
        double,double distance=0.7pt
    },
    every label/.style={
        font=\small,fill=white,inner sep=1.5pt
    }
]
    \coordinate (n0)   at (0,0);
    \coordinate (nA)   at (-4.1,1.3);
    \coordinate (nB)   at (-2.1,1.3);
    \coordinate (nK)   at (0,1.3);
    \coordinate (nS)   at (2.1,1.3);
    \coordinate (nABS) at (4.1,1.3);
    \coordinate (nP)   at (-3.1,2.6);
    \coordinate (nD2)  at (0,2.6);
    \coordinate (nD1)  at (3.1,2.6);
    \coordinate (nTop) at (0,3.9);

    \draw[lattice edge] (n0)--(nA)--(nP)--(nTop);
    \draw[lattice edge] (n0)--(nB)--(nP);
    \draw[lattice edge] (n0)--(nK)--(nP);
    \draw[lattice edge] (nK)--(nD2)--(nTop);
    \draw[lattice edge] (nK)--(nD1)--(nTop);
    \draw[lattice edge] (n0)--(nS)--(nD1);
    \draw[lattice edge] (n0)--(nABS)--(nD1);

    \node[lattice vertex,label=below:{$\mathcal Q_\varnothing$}]
        at (n0) {};
    \node[lattice vertex,label=left:{$\mathcal D_a$}]
        at (nA) {};
    \node[lattice vertex,label=above right:{$\mathcal D_b$}]
        at (nB) {};
    \node[lattice marked,label=left:{$\mathcal K$}]
        at (nK) {};
    \node[lattice vertex,label=above left:{$\mathcal D_s$}]
        at (nS) {};
    \node[lattice vertex,label=right:{$\mathcal D_{abs}$}]
        at (nABS) {};
    \node[lattice vertex,label=left:{$\mathcal M\otimes\mathcal M$}]
        at (nP) {};
    \node[lattice marked,label=left:{$\mathcal D_2$}]
        at (nD2) {};
    \node[lattice marked,label=right:{$\mathcal D_1$}]
        at (nD1) {};
    \node[lattice vertex,label=above:{$\mathcal P\rtimes_\alpha G$}]
        at (nTop) {};
    \node at (0,-0.78) {\small\textup{(III)}};
\end{tikzpicture}%
}
\end{minipage}

\caption{ In \textup{(I)} and
  \textup{(II)}, the thick edges mark the two cover relations involving
  the unique factor incomparable with $\mathcal P$. In \textup{(III)},
  the ten-element lattice of \Cref{eg no-BT}, every edge represents
  an inclusion of Jones index two, and
  $\mathcal D_t=\mathcal Q_\varnothing\rtimes\langle t\rangle$
  for $t\in\{a,b,s,abs\}$.}
\label{fig:three-lattices}
\label{fig:v4-pair}
\label{fig D8}
\end{figure}

\begin{example}\label{eg two nine-element lattices}
Let $\mathcal N\subset\mathcal M$ be a proper irreducible finite-index
inclusion of type $\mathrm{II}_1$ factors with property \textup{(BT)}.
Let $G=C_2\times C_2=\{0,a,b,a+b\}$, with subgroups
$A=\langle a\rangle$, $B=\langle b\rangle$, and $C=\langle a+b\rangle$.
Translation on the six-element set $\Omega=G\sqcup G/A$ induces a
permutation action $\alpha$ of $G$ on $\mathcal P=\mathcal M^{\otimes\Omega}$.
Fix $x=0\in G$ and take either $y=\bar 0=0+A\in G/A$ or $y=a\in G$.
Set
\begin{equation*}
    Q=\mathcal Q_{\Omega\setminus\{x,y\}},\qquad
    R_z=\mathcal Q_{\Omega\setminus\{z\}}
    \quad\text{for }z\in\{x,y\}.
\end{equation*}
Thus $Q$ has tensor factor $\mathcal N$ precisely at $x$ and $y$.

In \Cref{fig:v4-pair}, the elements of
$\mathcal Lat(Q\subseteq\mathcal P\rtimes_\alpha G)$ comparable with
$\mathcal P$ form an eight-element sublattice isomorphic to
$B_2\dotplus\mathcal Lat(G)$. 
In \textup{(I)}, $y=\bar 0$ is
fixed by $A$, and the only additional factor is $R_y\rtimes_\alpha A$,                                                                                                                
which covers $R_y$. 
In \textup{(II)}, $y=a$ and translation by
$a$ interchanges $x$ and $y$. The only additional factor in this case                                    
is $Q\rtimes_\alpha A$, which covers $Q$. Thus the two nine-element
lattices are nonisomorphic.
\end{example}

\subsection{What fails without property~\textup{(BT)}}

The following example illustrates the role of property \textup{(BT)} in \Cref{thm classification}.
Without this property, two distinct intermediate factors may have the same intersection with $\mathcal P$ and the same Fourier support.

\begin{example}\label{eg no-BT}
Let $\mathcal N=\mathcal N_0^{\otimes 2}$ for a type $\mathrm{II}_1$
factor $\mathcal N_0$, and let $\mathcal M=\mathcal N\rtimes_\sigma
\mathbb Z_2$, where $\sigma$ is the flip. Then
$\mathcal N\subset\mathcal M$ is irreducible of index two.
Set $\mathcal Q_\varnothing=\mathcal N^{\otimes 2}$ and
$\mathcal P=\mathcal M^{\otimes 2}$, and let
$G=\langle s\rangle\cong\mathbb Z_2$ act on $\mathcal P$ by the flip.

On the four $\mathcal N_0$-coordinates, the permutations
$a=(12)$, $b=(34)$, and $s=(13)(24)$ generate an outer action of
$D_8=\langle a,b,s\rangle$, with
\begin{equation*}
    \mathcal P=\mathcal Q_\varnothing\rtimes\langle a,b\rangle,
    \qquad
    \mathcal P\rtimes_\alpha G=\mathcal Q_\varnothing\rtimes D_8.
\end{equation*}
The intermediate factor $\mathcal K=\mathcal Q_\varnothing\rtimes
\langle ab\rangle$ is not of coordinate form, so property \textup{(BT)}
fails. Writing $v_a$ and $u_s$ for the unitaries implementing $a$ and
$s$, respectively, we obtain from $(as)^2=ab$ that
\begin{equation*}
    \mathcal D_1
    =\mathcal Q_\varnothing\rtimes\langle ab,s\rangle
      =\mathcal K\oplus\mathcal K u_s,\quad
    \mathcal D_2
=\mathcal Q_\varnothing\rtimes\langle as\rangle
      =\mathcal K\oplus\mathcal K v_a u_s.
\end{equation*}
Thus $\mathcal D_1\cap\mathcal P=\mathcal D_2\cap\mathcal P=\mathcal K$.
By the Galois correspondence,
$\mathcal Lat(\mathcal Q_\varnothing\subseteq\mathcal P\rtimes_\alpha G)
\cong\mathcal Lat(D_8)$. This lattice has ten elements and fifteen covers,
each of Jones index two, as shown in \Cref{fig:three-lattices}\textup{(III)}.
\end{example}



\begin{thebibliography}{99}

\bibitem{Aschbacher-08}
M.~Aschbacher,
\emph{On intervals in subgroup lattices of finite groups},
J. Amer. Math. Soc. \textbf{21} (2008), no.~3, 809--830.
MR~2393428.

\bibitem{Bisch1994}
D.~Bisch,
\emph{A note on intermediate subfactors},
Pacific J. Math. \textbf{163} (1994), no.~2, 201--216.
MR~1262294.

\bibitem{BJ-97}
D.~Bisch and V.~Jones,
\emph{Algebras associated to intermediate subfactors},
Invent. Math. \textbf{128} (1997), no.~1, 89--157.
MR~1437496.

\bibitem{GK-96}
L.~Ge and R.~Kadison,
\emph{On tensor products for von Neumann algebras},
Invent. Math. \textbf{123} (1996), no.~3, 453--466.
MR~1383957.

\bibitem{GJ}
P.~Grossman and V.~F.~R.~Jones,
\emph{Intermediate subfactors with no extra structure},
J. Amer. Math. Soc. \textbf{20} (2007), no.~1, 219--265.
MR~2257402.

\bibitem{HSX-21}
X.~Hu, R.~Shi, and F.~Xu,
\emph{On a composition of subfactors with group subfactors},
Sci. China Math. \textbf{64} (2021), no.~2, 373--384.
MR~4211133.

\bibitem{ILP-98}
M.~Izumi, R.~Longo, and S.~Popa,
\emph{A Galois correspondence for compact groups of automorphisms
of von Neumann algebras with a generalization to Kac algebras},
J. Funct. Anal. \textbf{155} (1998), no.~1, 25--63.
MR~1622812.

\bibitem{Jones-83}
V.~F.~R.~Jones,
\emph{Index for subfactors},
Invent. Math. \textbf{72} (1983), no.~1, 1--25.
MR~0696688.

\bibitem{JS-97}
V.~Jones and V.~S.~Sunder,
\emph{Introduction to subfactors},
London Math. Soc. Lecture Note Ser., vol.~234,
Cambridge University Press, Cambridge, 1997, xii+162~pp.
MR~1473221.

\bibitem{NV-00}
D.~Nikshych and L.~Vainerman,
\emph{A characterization of depth $2$ subfactors of $\mathrm{II}_1$ factors},
J. Funct. Anal. \textbf{171} (2000), no.~2, 278--307.
MR~1745634.

\bibitem{Palcoux-18}
S.~Palcoux,
\emph{Ore's theorem on cyclic subfactor planar algebras and beyond},
Pacific J. Math. \textbf{292} (2018), no.~1, 203--221.
MR~3708264.

\bibitem{Palfy-95}
P.~P.~P\'alfy,
\emph{Intervals in subgroup lattices of finite groups},
in \emph{Groups '93 Galway/St.~Andrews, Vol.~2},
London Math. Soc. Lecture Note Ser., vol.~212,
Cambridge University Press, Cambridge, 1995, pp.~482--494.
MR~1337290.

\bibitem{SW-94}
T.~Sano and Y.~Watatani,
\emph{Angles between two subfactors},
J. Operator Theory \textbf{32} (1994), no.~2, 209--241.
MR~1338739.

\bibitem{Watatani-96}
Y.~Watatani,
\emph{Lattices of intermediate subfactors},
J. Funct. Anal. \textbf{140} (1996), no.~2, 312--334.
MR~1409040.

\bibitem{XuLattices}
F.~Xu,
\emph{On representing some lattices as lattices of intermediate
subfactors of finite index},
Adv. Math. \textbf{220} (2009), no.~5, 1317--1356.
MR~2493615.

\bibitem{Xu-GHJ-10}
F.~Xu,
\emph{On intermediate subfactors of Goodman-de la Harpe-Jones subfactors},
Comm. Math. Phys. \textbf{298} (2010), no.~3, 707--739.
MR~2670925.

\bibitem{Xu-13}
F.~Xu,
\emph{On a problem about tensor products of subfactors},
Adv. Math. \textbf{246} (2013), 128--143.
MR~3091803.

\end{thebibliography}
\end{document}